\documentclass[12pt,reqno]{amsart}
\usepackage{amsmath,amssymb,mathrsfs}
\usepackage[textwidth=16cm,hmarginratio=1:1]{geometry}
\usepackage[colorlinks=true,linkcolor=blue,citecolor=blue,urlcolor=blue]{hyperref}

\theoremstyle{plain}
\newtheorem{theorem}{Theorem}[section]

\newtheorem{lemma}[theorem]{Lemma}
\newtheorem{corollary}[theorem]{Corollary}
\theoremstyle{remark}
\newtheorem{remark}[theorem]{Remark}
\newtheorem{example}[theorem]{Example}
\numberwithin{equation}{section}

\title{Prime Factor Multiplicities in Determinantial Modules}
\author{Yingjin Bi}
\address{Department of Mathematics, Harbin Engineering University}
\address{Research Institute for Mathematical Sciences, Kyoto University}
\email{yingjinbi@mail.bnu.edu.cn}
\date{}

\begin{document}
\raggedbottom

\begin{abstract}
For symmetric quiver Hecke algebras, we prove that the Lusztig parameters
$H_k=\mathbf a^{\mathbf w}(M_k)$ of the Bao--Ye--M\'enard seed modules
satisfy $H_k=e_k+\sum_{j<k}c_{jk}H_j$ with $c_{jk}\geq0$.
Each $c_{jk}$ is a difference of $\varepsilon_{i_j}^*$-values on two
interval determinantial modules and equals
$m_{j,k-1}(\Lambda_{i_k})-m_{j,k}(\Lambda_{i_k})$, where
$m_{j,k}(\Lambda)$ is the multiplicity of $M_j$ in
$M(w_{\leq k}\Lambda,v_{\leq k}\Lambda)$.
For every dominant integral weight $\Lambda$, the $c_{jk}$ determine
all prime multiplicities. We also compute each $m_{j,k}(\Lambda)$
directly from a single interval module.
\end{abstract}
\maketitle

\section{Introduction}
\label{sec:introduction}

In finite types $A$, $D$, and $E$, Leclerc
\cite[Corollary~4.4]{leclerc2016cluster} constructed an initial cluster
in a subalgebra of the coordinate ring of an open Richardson variety
from irreducible factors of generalized minors.
M\'enard~\cite{menard2022seeds} subsequently gave a mutation algorithm
for such an initial seed. Bao and Ye~\cite{bao2025upper} extended this
construction to arbitrary symmetrizable Kac--Moody type. We call the
resulting seed the Bao--Ye--M\'enard seed.

Kashiwara, Kim, Oh, and Park~\cite{kkop2018strata} introduced the
category $\mathscr C_{w,v}$ and its determinantial modules. In
\cite{bi2026monoidalrichardson}, we realized the Bao--Ye--M\'enard seed
variables for a symmetric quiver Hecke algebra as self-dual simple
modules in $\mathscr C_{w,v}$. These modules were indexed by positions
in a reduced expression of $w$ and identified with factors of
determinantial modules. Kashiwara, Kim, Oh, and Park~\cite{kashiwara2026seed}
obtained another family of seed modules by applying Saito reflection
functors $\mathscr F_i$ and crystal operators $\mathscr K_i$.
Lemma~\ref{lem:seed-labels} matches the two families position by position.

The Lusztig parameter of a determinantial module
$M(w\Lambda,v\Lambda)$ is known in every symmetric type
\cite[Theorem~3.2]{bi2026parameters}. In finite type $ADE$, Demazure
weaves also yield the parameters of its seed factors and their
multiplicities in prefix determinantial modules
\cite[Proposition~4.4 and Theorem~4.6]{bi2026parameters}.
The present paper computes the parameters of the individual seed modules
and the multiplicities at every prefix in all symmetric types. The
argument compares the factorizations associated with two successive
prefixes. If the leftmost subexpression omits the new position, the
change in each earlier multiplicity becomes a coefficient in the
recursion.

\subsection*{Notation}
Let $A=(a_{ij})_{i,j\in I}$ be a symmetric generalized Cartan matrix.
We work over an algebraically closed field of characteristic zero.
Let $\mathfrak g$ be the associated Kac--Moody algebra.
Fix a root datum with weight lattice $P$, simple roots $\alpha_i$,
simple coroots $h_i$, and fundamental weights $\Lambda_i$. The pairing
satisfies $\langle h_i,\Lambda_j\rangle=\delta_{ij}$. We write
\[
 P^+=\{\Lambda\in P\mid \langle h_i,\Lambda\rangle\geq 0
                  \text{ for all }i\in I\}.
\]
Let $v\leq w$ in the Bruhat order of the Weyl group $W$ and fix a
reduced expression $\mathbf w=(i_1,\ldots,i_r)$ of $w$.
The leftmost reduced subexpression for $v$ uses the lexicographically
smallest tuple $p_1<\cdots<p_{\ell(v)}$ such that
$v=s_{i_{p_1}}\cdots s_{i_{p_{\ell(v)}}}$. Write
\[
 J=[1,r]^{\mathbf w}_v=[1,r]\setminus\{p_1,\ldots,p_{\ell(v)}\},
 \qquad J_k=J\cap[1,k].
\]
For a position interval $[a,b]$, let $w_{[a,b]}$ be the product of all
simple reflections in that interval, and let $v_{[a,b]}$ be the product
of the selected reflections. Both products are taken in increasing
position order, and an empty product is the identity. Set
$w_{\leq k}=w_{[1,k]}$ and $v_{\leq k}=v_{[1,k]}$.

For $y\leq x$ and $\Lambda\in P^+$, let $M(x\Lambda,y\Lambda)$ be
the determinantial module representing the unipotent quantum minor
$D(x\Lambda,y\Lambda)$. We abbreviate
\[
 D_{a,b}(\Lambda)
   =M(w_{[a,b]}\Lambda,v_{[a,b]}\Lambda),\qquad
 D_k(\Lambda)=D_{1,k}(\Lambda).
\]
In particular, $D_{a,b}(\Lambda)=\mathbf1$ if $a>b$.
For a simple module $X$, $\varepsilon_i^*(X)$ is the length of its
right $i$-string, equivalently the greatest $n$ for which the right
restriction $E_i^{*n}X$ is nonzero.

\subsection*{Main results}
Let $B_u$ be the self-dual simple module at the original vertex $u$
of the Bao--Ye--M\'enard seed. Its vertices are indexed by $J$ via
the bijection $\Phi$ of \cite[Theorem~1.1]{bi2026monoidalrichardson}.
For $k\in J$ put
\[
 M_k=B_{\Phi^{-1}(k)},\qquad H_k=\mathbf a^{\mathbf w}(M_k).
\]
Here $\mathbf a^{\mathbf w}$ is the Lusztig parameter associated with the
ordered roots $\beta_t=w_{\leq t-1}\alpha_{i_t}$, and $e_t$ denotes the
$t$-th standard basis vector of $\mathbb Z^r$. Modules at frozen vertices
are included in the family $(M_k)_{k\in J}$.

\begin{theorem}[Theorem~\ref{thm:positive-KF-recursion}]
\label{thm:intro-parameters}
For $j,k\in J$ with $j<k$, set $t=i_k$, $\lambda=\Lambda_t$,
$x=w_{[j+1,k-1]}$ and $y=v_{[j+1,k-1]}$. The integers
\begin{equation}
\label{eq:intro-interval}
 c_{jk}
 =\varepsilon_{i_j}^*\!\bigl(M(xs_t\lambda,y\lambda)\bigr)
  -\varepsilon_{i_j}^*\!\bigl(M(x\lambda,y\lambda)\bigr)
\end{equation}
are nonnegative. For every $k\in J$,
\begin{equation}
\label{eq:intro-recursion}
 H_k=e_k+\sum_{\substack{j\in J\\j<k}} c_{jk}H_j.
\end{equation}
\end{theorem}

Once the right string lengths in \eqref{eq:intro-interval} are known,
the vectors $H_k$ can be computed in increasing order of $k$. The
crystal construction \eqref{eq:minor-crystal-recipe} supplies the two
simple classes at which these lengths are evaluated. If $k$ is the
smallest element of $J$, then $H_k=e_k$. In general, $c_{jk}$ is the
coefficient of $H_j$ in the recursion, although columns $H_q$ with
$j<q<k$ may also contribute to $(H_k)_j$.

We use $\odot$ for the self-dual normalization of a convolution of
pairwise strongly commuting self-dual real simples. Indexed products
are always taken in increasing position order. Zeroth powers and empty
products are understood to be the unit.

\begin{theorem}[Theorem~\ref{thm:prefix-factorization-direct} and Theorem~\ref{thm:prefix-determinantial-multiplicities}]
\label{thm:intro-multiplicities}
Let $1\leq k\leq r$ and $\Lambda\in P^+$. There is a factorization
\[
 D_k(\Lambda)\simeq
 \bigodot_{j\in J_k}M_j^{\odot m_{j,k}(\Lambda)}.
\]
The exponents are unique nonnegative integers. Up to grading shift,
the prime factors of $D_k(\Lambda)$ are precisely the $M_j$ with
$m_{j,k}(\Lambda)>0$. For $j\in J_k$ write
$d_{j,k}(\Lambda)=\langle h_{i_j},v_{[j,k]}\Lambda\rangle$. Then
\begin{align}
 m_{j,k}(\Lambda)
 &=d_{j,k}(\Lambda)
   -\varepsilon_{i_j}^*\!\left(D_{j+1,k}(\Lambda)\right),
       \label{eq:intro-direct-multiplicity}\\
 &=d_{j,k}(\Lambda)
   -\sum_{\substack{q\in J_k\\j<q}} c_{jq}d_{q,k}(\Lambda).
       \label{eq:intro-triangular-multiplicity}
\end{align}
In particular, if $k\in J$, then
$m_{k,k}(\Lambda)=\langle h_{i_k},\Lambda\rangle$.
\end{theorem}

For a fixed pair $(\mathbf w,v)$, the coefficients $c_{jq}$ in
\eqref{eq:intro-triangular-multiplicity} are independent of the
dominant weight. To compute a single multiplicity,
\eqref{eq:intro-direct-multiplicity} requires only the right string
length of $D_{j+1,k}(\Lambda)$.
Corollary~\ref{cor:rigged-multiplicity} reads this length from the
rigged configuration of the same interval module.

For $j<k$ in $J$, the connection between the two theorems is
\[
 c_{jk}=m_{j,k-1}(\Lambda_{i_k})-m_{j,k}(\Lambda_{i_k}).
\]
Indeed, the PBW parameters of $D_k(\Lambda_{i_k})$ and
$D_{k-1}(\Lambda_{i_k})$ differ only at position $k$, where the
new coordinate equals one. Comparing the two seed factorizations yields
the recursion for $H_k$. The canonical epimorphism for determinantial
modules in \cite[Theorem~10.3.1]{kkko2018monoidal} explains why each
difference in \eqref{eq:intro-interval} is nonnegative.

Section~\ref{sec:preliminaries} fixes the PBW and crystal conventions
and identifies the two labelings of the seed modules.
Section~\ref{sec:parameters} computes their PBW coordinates and proves
the all-prefix factorization and the direct multiplicity formula.
Section~\ref{sec:multiplicities} then compares consecutive prefixes,
derives both the interval coefficients and the coroot formula for the
multiplicities, and concludes with examples in affine and finite type.

\section{Quiver Hecke algebras and seed modules}
\label{sec:preliminaries}

\subsection{Modules and crystal operators}

Set $Q^+=\bigoplus_{i\in I}\mathbb Z_{\geq0}\alpha_i$ and $Q^-=-Q^+$.
Let $\mathbf k$ be the ground field. We take symmetric quiver Hecke
parameters, so $Q_{ij}(u,v)$ depends only on $u-v$ whenever $i\ne j$.
For $\alpha\in Q^+$, let $I^\alpha$ be the set of words
$\mathbf u=(u_1,\ldots,u_d)$ satisfying
$\sum_p\alpha_{u_p}=\alpha$. The algebra $R(\alpha)$ has
idempotents $e(\mathbf u)$, polynomial generators $x_p$, and crossings
$\sigma_p$, with degrees
\[
 \deg e(\mathbf u)=0,\qquad \deg x_p=2,\qquad
 \deg(\sigma_p e(\mathbf u))=-a_{u_p,u_{p+1}}.
\]
We follow the conventions of \cite[Section~2]{kkop2018strata}.
Write $R\text{-}\mathrm{gmod}=\bigoplus_{\alpha\in Q^+}
R(\alpha)\text{-}\mathrm{gmod}$ for the category of finite-dimensional
graded modules. For an $R(\alpha)$-module $M$, set
$\operatorname{wt}(M)=-\alpha$. The grading shift satisfies
$(qM)_d=M_{d-1}$. Duality is the graded linear dual with respect to
the anti-involution fixing the generators. Each simple module has
a unique self-dual grading shift. The tensor unit $\mathbf1$ is
$\mathbf k$ in degree zero over $R(0)=\mathbf k$.

For $\beta,\gamma\in Q^+$, set
$e(\beta,\gamma)=\sum_{\mathbf u\in I^\beta,\,\mathbf v\in I^\gamma}
e(\mathbf u\mathbf v)$. The convolution of an $R(\beta)$-module $M$
and an $R(\gamma)$-module $N$ is
\[
 M\circ N=R(\beta+\gamma)e(\beta,\gamma)
    \otimes_{R(\beta)\otimes R(\gamma)}(M\otimes N).
\]
Write $M\nabla N=\operatorname{hd}(M\circ N)$. A simple module $M$
is \emph{real} if $M\circ M$ is simple, and \emph{affreal} if it is
real and admits an affinization in the sense of
\cite[Section~2.3]{kashiwara2026seed}. Two simple modules strongly
commute if their convolution is simple. For a pairwise strongly
commuting family of self-dual real simples, $\odot$ denotes the unique
self-dual shift of the convolution. We take $M^{\odot0}=\mathbf1$.
A simple module of positive root height is \emph{prime} if each of
its factorizations into two simple modules has a factor isomorphic
to a grading shift of $\mathbf1$.

For a simple $R(\alpha)$-module $S$, the left and right string lengths
are
\[
 \begin{aligned}
 \varepsilon_i(S)&=\max\{n\geq0\mid
                e(n\alpha_i,\alpha-n\alpha_i)S\ne0\},\\
 \varepsilon_i^*(S)&=\max\{n\geq0\mid
                e(\alpha-n\alpha_i,n\alpha_i)S\ne0\}.
 \end{aligned}
\]
These restrictions vanish if $\alpha-n\alpha_i\notin Q^+$. Write
$E_i^nS$ and $E_i^{*n}S$ for the corresponding left and right
restrictions, viewed as $R(\alpha-n\alpha_i)$-modules. Let
$L(n\alpha_i)$ be the unique self-dual simple $R(n\alpha_i)$-module,
and set $L(i)=L(\alpha_i)$. For self-dual $S$, the crystal operators
$\widetilde F_i^{\,n}$ and $(\widetilde F_i^*)^n$ give the self-dual
shifts of $L(n\alpha_i)\nabla S$ and $S\nabla L(n\alpha_i)$,
respectively. Their one-step operators have partial inverses
$\widetilde E_i$ and $\widetilde E_i^*$, with value zero when the
inverse is undefined. We write
\[
 \widetilde E_i^{\max}S=\widetilde E_i^{\,\varepsilon_i(S)}S,
 \qquad
 \widetilde E_i^{*\max}S=(\widetilde E_i^*)^{\varepsilon_i^*(S)}S.
\]

With $\mathcal A=\mathbb Z[q,q^{-1}]$, the categorification isomorphism
identifies $K_0(R\text{-}\mathrm{gmod})$ with the integral quantum
unipotent coordinate ring $A_q(\mathfrak n)_{\mathcal A}$, the graded
dual of the divided-power integral form of $U_q^-(\mathfrak g)$ in
our convention. Convolution induces multiplication and $[qM]=q[M]$.
Self-dual simples correspond to upper global basis elements.
If $b_S\in B(\infty)$ indexes $S$, its left and right string lengths
are $\varepsilon_i(b_S)$ and $\varepsilon_i^*(b_S)$, respectively
\cite{kkko2018monoidal,kkop2018strata}.

\subsection{PBW parameters and determinantial modules}

For an $R(\alpha)$-module $M$ put
\[
 \begin{aligned}
 \mathbf W(M)&=\{\beta\in Q^+\cap(\alpha-Q^+)\mid
                         e(\beta,\alpha-\beta)M\ne0\},\\
 \mathbf W^*(M)&=\{\beta\in Q^+\cap(\alpha-Q^+)\mid
                         e(\alpha-\beta,\beta)M\ne0\}.
 \end{aligned}
\]
For direct sums, take unions of the supports. The categories
$\mathscr C_w$ and $\mathscr C_{*,v}$ are defined by the conditions
$\mathbf W(M)\subseteq Q^+\cap w(Q^-)$ and
$\mathbf W^*(M)\subseteq Q^+\cap v(Q^+)$, respectively. Put
$\mathscr C_{w,v}=\mathscr C_w\cap\mathscr C_{*,v}$.

For a reduced word $\mathbf w=(i_1,\ldots,i_r)$, put
$\beta_k=w_{\leq k-1}\alpha_{i_k}$. These are the roots in
$\Delta_+\cap w(\Delta_-)$, where $\Delta_+$ and $\Delta_-$ denote the
positive and negative roots. The sequence
$\beta_1\prec\cdots\prec\beta_r$ is the initial segment of a convex
preorder on $\Delta_+$ \cite[Propositions~1.21 and~1.24]{kkop2018strata}.
Fix a convex order refining this preorder. Let $L(\beta_k)$ be the
self-dual cuspidal module for $\beta_k$ in this order. For
$\mathbf a\in\mathbb Z_{\geq0}^r$, the standard module
\[
 P^{\mathbf w}(\mathbf a)
 =q^{\sum_k\binom{a_k}{2}}\,
   L(\beta_r)^{\circ a_r}\circ\cdots\circ L(\beta_1)^{\circ a_1}
\]
has simple head. For a simple $S\in\mathscr C_w$, its Lusztig parameter
$\mathbf a^{\mathbf w}(S)$ is the unique $\mathbf a$ for which $S$ is
isomorphic, up to grading shift, to the head of $P^{\mathbf w}(\mathbf a)$.
Cuspidal decomposition and the description of $\mathscr C_w$ by cuspidal
support give a bijection between $\mathbb Z_{\geq0}^r$ and the
isomorphism classes of self-dual simples in $\mathscr C_w$
\cite[Theorem~2.8 and Proposition~2.18]{kkop2018strata}.
The transition matrix from the standard classes to the simple classes
is triangular with units on the diagonal. Thus the standard classes
form an $\mathcal A$-basis of $K_0(\mathscr C_w)$
\cite[Proposition~2.15]{kkop2018strata}.

\begin{lemma}[Additivity and extension of PBW parameters]
\label{lem:pbw-calculus}
Let $S,T$ be simple modules in $\mathscr C_w$.
\begin{enumerate}
\item If $S\circ T$ is simple, then
\[
 \mathbf a^{\mathbf w}(S\circ T)
 =\mathbf a^{\mathbf w}(S)+\mathbf a^{\mathbf w}(T).
\]
\item If $\mathbf u=(i_1,\ldots,i_k)$ and $S\in\mathscr C_{w_{\leq k}}$,
then $S\in\mathscr C_w$ and
$\mathbf a^{\mathbf w}(S)=(\mathbf a^{\mathbf u}(S),0,\ldots,0)$.
\end{enumerate}
\end{lemma}

\begin{proof}
In the dual PBW expansion of a product, the leading parameter is the
sum of the leading parameters of the two factors
\cite[Section~4]{kimura2012quantum}.
The corresponding additivity formula appears in
\cite[(2.6)]{bi2026parameters}. When the convolution is simple, its
leading parameter is precisely its Lusztig parameter. For a prefix,
the first $k$ cuspidal modules agree for the two words. Appending zeros
therefore leaves both the standard module and its simple head unchanged.
\end{proof}

For $v\leq w$ and $\Lambda\in P^+$, the determinantial module
$M(w\Lambda,v\Lambda)$ is the self-dual simple corresponding to the
unipotent quantum minor $D(w\Lambda,v\Lambda)$. It belongs to
$\mathscr C_{w,v}$ and is a module over $R(v\Lambda-w\Lambda)$.
In particular $M(\mu,\mu)=\mathbf1$ for every extremal weight $\mu$.
For reduced words $\mathbf w=(i_1,\ldots,i_r)$ and
$\mathbf v=(j_1,\ldots,j_m)$, put
\[
 b_k=\langle h_{i_k},s_{i_{k+1}}\cdots s_{i_r}\Lambda\rangle,
 \qquad
 d_l=\langle h_{j_l},s_{j_{l+1}}\cdots s_{j_m}\Lambda\rangle.
\]
The exponents are nonnegative by reducedness and dominance.
The extremal-string identities in the proof of
\cite[Proposition~4.1]{kkop2018strata} give
\begin{equation}\label{eq:minor-crystal-recipe}
 M(w\Lambda,v\Lambda)\simeq
 (\widetilde E_{j_1}^*)^{d_1}\cdots(\widetilde E_{j_m}^*)^{d_m}
 \widetilde F_{i_1}^{\,b_1}\cdots\widetilde F_{i_r}^{\,b_r}\mathbf1.
\end{equation}
The operators act from right to left. The unstarred operators produce
$M(w\Lambda,\Lambda)$; the starred operators then move its second
endpoint through the successive suffixes of $\mathbf v$.
To compute $\varepsilon_i^*(M(w\Lambda,v\Lambda))$ in $B(\infty)$,
one starts at the weight-zero crystal element and follows
\eqref{eq:minor-crystal-recipe}, using $\widetilde f$ and
$\widetilde e^*$ for the corresponding crystal operators. One then
applies $\widetilde e_i^*$ to the resulting element until the next
application gives zero. The number of nonzero applications is the
required string length.

We now return to the leftmost subexpression of $v$ in $\mathbf w$ and
its set $J$ of omitted positions. Write $w_{\geq e}=w_{[e,r]}$ and
$v_{\geq e}=v_{[e,r]}$. In the left-to-right greedy construction,
the position $e$ is selected exactly when
$s_{i_e}v_{\geq e}<v_{\geq e}$. At an omitted position,
$v_{\geq e}=v_{\geq e+1}$ and $v_{\geq e}^{-1}h_{i_e}$ is a positive
coroot. Define
\begin{equation}\label{eq:delta-definition}
 \bigl(\boldsymbol\delta_{\mathbf w,v}(\Lambda)\bigr)_e=
 \begin{cases}
 \langle v_{\geq e}^{-1}h_{i_e},\Lambda\rangle,&e\in J,\\
 0,&e\notin J.
 \end{cases}
\end{equation}

\begin{theorem}[{\cite[Theorem~3.2]{bi2026parameters}}]
\label{thm:parameter-minors}
For $v\leq w$, every reduced expression $\mathbf w$ of $w$, and every
$\Lambda\in P^+$, one has
\[
 \mathbf a^{\mathbf w}\bigl(M(w\Lambda,v\Lambda)\bigr)
   =\boldsymbol\delta_{\mathbf w,v}(\Lambda).
\]
\end{theorem}

\subsection{Reflection and the \texorpdfstring{$KF$}{KF} construction}

Let $(R\text{-}\mathrm{gmod})_i=\ker E_i$ and
\({}_i(R\text{-}\mathrm{gmod})=\ker E_i^*\). The reflection functor
is a monoidal equivalence
\begin{equation}\label{eq:F_i}
 \mathscr F_i\colon(R\text{-}\mathrm{gmod})_i
                       \longrightarrow {}_i(R\text{-}\mathrm{gmod}).
\end{equation}
For a simple $S$, put
\[
 \varphi_i^*(S)=\varepsilon_i^*(S)+\langle h_i,\operatorname{wt}(S)\rangle,
 \qquad
 \mathfrak b_i(S)=\varepsilon_i(S)+\varphi_i^*(S).
\]
The crystal inequality implies $\mathfrak b_i(S)\geq0$. If $E_iS=0$,
then $\varphi_i^*(S)=\mathfrak b_i(S)$ and Saito's reflection gives
\[
 \mathscr F_i(S)\simeq
     \widetilde F_i^{\,\varphi_i^*(S)}\bigl(\widetilde E_i^{*\max}S\bigr)
\]
on simple classes, up to grading shift
\cite[Section~2.5, (2.3)]{kashiwara2026seed}.
For an arbitrary self-dual simple $S$, set
$U=\widetilde E_i^{\max}S$ and $V=\widetilde E_i^{*\max}S$.
The operators of \cite[Definition~2.18]{kashiwara2026seed} act on
simple classes by
\[
 \mathscr K_i(S)=\widetilde F_i^{\,\mathfrak b_i(U)}U,
 \qquad
 \mathscr K_i^*(S)=(\widetilde F_i^*)^{\mathfrak b_i(V)}V.
\]

A $KF$ sequence for $\mathbf w$ assigns a letter
$\mathsf c_t\in\{\mathsf k,\mathsf f\}$ to each position. Write
$\mathscr G_t=\mathscr K_{i_t}$ if $\mathsf c_t=\mathsf k$ and
$\mathscr G_t=\mathscr F_{i_t}$ if $\mathsf c_t=\mathsf f$.
After each operator, including each reflection, we choose the unique
self-dual representative of the resulting simple class.
For $1\leq k\leq r$, the $KF$ module at position $k$ is
\[
 U_k=
 \begin{cases}
 \mathscr G_1\cdots\mathscr G_{k-1}\bigl(L(i_k)\bigr),
                       &\mathsf c_k=\mathsf k,\\[2pt]
 \mathscr G_1\cdots\mathscr G_{k-1}
    \bigl(M(w_{\geq k}\Lambda_{i_k},\Lambda_{i_k})\bigr),
                       &\mathsf c_k=\mathsf f .
 \end{cases}
\]
At step $t<k$, the intermediate module belongs to
$\mathscr C_{w_{\geq t+1}}$. Since
$w_{\geq t+1}^{-1}\alpha_{i_t}>0$, the left support condition implies
$E_{i_t}=0$ throughout this category. Consequently, every reflection
is applied within its domain. The family $(U_k)_{k=1}^r$ underlies a monoidal seed of
$\mathscr C_w$ \cite[Proposition~5.7]{kashiwara2026seed}.

For the sequence associated with $(\mathbf w,v)$, we take
$\mathsf c_t=\mathsf k$ at omitted positions $t\in J$ and
$\mathsf c_t=\mathsf f$ at selected positions $t\notin J$. By
\cite[Theorem~6.8]{kashiwara2026seed}, the subfamily $(U_k)_{k\in J}$
underlies a monoidal seed of $\mathscr C_{w,v}$. It includes the frozen
variables. Its modules are affreal and pairwise strongly commuting.

\begin{lemma}[The position labels of the seed modules]
\label{lem:seed-labels}
Let \(\mathcal V\) be the vertex set of the Bao--Ye--M\'enard seed,
let \(B_a\) be the self-dual simple module at \(a\in\mathcal V\),
and let \(\Phi\colon\mathcal V\to J\) be the bijection of
\cite[Theorem~5.11 and Remark~5.12]{bi2026monoidalrichardson}.
Write \(M_k=B_{\Phi^{-1}(k)}\). If \(U_k\) is the self-dual \(KF\) module at \(k\in J\), then
\[
 U_k\simeq M_k\qquad(k\in J).
\]
\end{lemma}

\begin{proof}
In symmetric type, the two families are known to agree up to relabeling
and grading shift
\cite[Introduction, p.~6, and Proposition~6.10(ii)]{kashiwara2026seed}.
Thus there is a permutation \(\sigma\) of \(J\) such that
\(M_k\simeq U_{\sigma(k)}\) up to shift.
Put \(D=M(w_{\leq k}\Lambda_{i_k},
v_{\leq k}\Lambda_{i_k})\). By
\cite[Theorem~5.11]{bi2026monoidalrichardson},
\(M_k\) is a convolution factor of \(D\).
In the specialization of \(K_0(\mathscr C_w)\) at \(q=1\), the classes
of the \(U_j\) are pairwise nonassociate prime elements, with frozen
variables kept noninvertible
\cite[p.~51, immediately before Proposition~6.10]{kashiwara2026seed}.
By part~(i) of that proposition, the class of \(D\) is a product of
the classes of \(U_j\) with \(j\leq k\). Primality therefore gives
\(\sigma(k)\leq k\). A permutation of a finite totally ordered set
that satisfies this inequality for every element must be the identity.
Finally, the two modules at each position are self-dual, so the grading
shift is zero.
\end{proof}

We henceforth write \(M_k\) for the common self-dual module at position
\(k\in J\).

\section{Seed coordinates and direct multiplicities}
\label{sec:parameters}

\subsection{The coordinates of a seed module}

For \(k\in J\), put \(H_k=\mathbf a^{\mathbf w}(M_k)\) and
\(X_k^{(k)}=L(i_k)\). For \(t=k-1,\ldots,1\), let \(X_t^{(k)}\)
be the unique self-dual shift of \(\mathscr G_t(X_{t+1}^{(k)})\).
Then \(X_1^{(k)}\simeq M_k\) by Lemma~\ref{lem:seed-labels}.

\begin{theorem}\label{thm:KF-lusztig-parameters}
For every \(k\in J\),
\begin{equation}\label{eq:KF-lusztig-parameters}
 H_k=e_k+\sum_{\substack{t\in J\\t<k}}
           \varepsilon_{i_t}^*(X_{t+1}^{(k)})e_t .
\end{equation}
\end{theorem}

\begin{proof}
Throughout this proof, identifications are understood up to grading
shift. Let \(\mathbf j\) be a reduced word for \(x\), and assume that
\(\ell(s_ix)=\ell(x)+1\). We first claim that every simple
\(X\in\mathscr C_x\) satisfies
\begin{align}
 \mathbf a^{(i,\mathbf j)}(\mathscr F_iX)
   &=(0,\mathbf a^{\mathbf j}(X)),\label{eq:KF-prepend-F}\\
 \mathbf a^{(i,\mathbf j)}(\mathscr K_iX)
   &=(\varepsilon_i^*(X),\mathbf a^{\mathbf j}(X)).
       \label{eq:KF-prepend-K}
\end{align}
Indeed, \(x^{-1}\alpha_i>0\), and hence \(\alpha_i\notin x(Q^-)\).
The left support condition defining \(\mathscr C_x\) then gives
\(E_iX=0\).
Put \(Y=\mathscr F_iX\). Both \(Y\) and \(\mathscr K_iX\) are simple
in \(\mathscr C_{s_ix}\)
\cite[Propositions~2.3(i) and~3.1(iii)]{kashiwara2026seed}.

Let \(T_i\) denote the inverse of \(\mathscr F_i\) on simple
isomorphism classes. For a simple \(Z\in\mathscr C_{s_ix}\), the
PBW recursion \cite[(2.5)]{bi2026parameters} reads
\[
 \mathbf a^{(i,\mathbf j)}(Z)=
 \bigl(b,\mathbf a^{\mathbf j}(T_i((\widetilde E_i^*)^b Z))\bigr),
 \qquad b=\varepsilon_i^*(Z).
\]
Since \(\varepsilon_i^*(Y)=0\) and \(T_iY\simeq X\), this gives
\eqref{eq:KF-prepend-F}. Set \(m=\varepsilon_i^*(X)\). The crystal
identity in the proof of \cite[Lemma~2.19(iii)]{kashiwara2026seed}
gives \(\mathscr K_iX\simeq(\widetilde F_i^*)^mY\).
This module has starred string length \(m\), and applying
\((\widetilde E_i^*)^m\) returns \(Y\). The same recursion gives
\eqref{eq:KF-prepend-K}.

For the suffix \((i_k,\ldots,i_r)\), the parameter of
\(X_k^{(k)}=L(i_k)\) is \((1,0,\ldots,0)\). At each subsequent step
\(t=k-1,\ldots,1\), the suffix \((i_t,\ldots,i_r)\) remains reduced,
and \(X_{t+1}^{(k)}\in\mathscr C_{w_{\geq t+1}}\). Thus
\eqref{eq:KF-prepend-F} and \eqref{eq:KF-prepend-K} insert the stated
\(t\)-th coordinate without changing any later coordinate. This proves
\eqref{eq:KF-lusztig-parameters}.
\end{proof}

\subsection{Factorization of a prefix determinantial module}

For \(1\leq k\leq r\), put \(J_k=J\cap[1,k]\). Recall that
\[
 D_{a,b}(\Lambda)=M(w_{[a,b]}\Lambda,v_{[a,b]}\Lambda),
 \qquad D_k(\Lambda)=D_{1,k}(\Lambda).
\]
We take \(D_{a,b}(\Lambda)=\mathbf1\) if \(a>b\). For \(j\in J_k\), set
\[
 d_{j,k}(\Lambda)=\langle h_{i_j},v_{[j,k]}\Lambda\rangle.
\]

\begin{theorem}[Direct multiplicity formula]
\label{thm:prefix-factorization-direct}
For every \(1\leq k\leq r\) and every \(\Lambda\in P^+\),
\[
 D_k(\Lambda)\simeq
 \bigodot_{j\in J_k}M_j^{\odot m_{j,k}(\Lambda)}.
\]
The exponents are unique nonnegative integers. The modules $M_j$
with $m_{j,k}(\Lambda)>0$ are all the prime convolution factors of
$D_k(\Lambda)$, up to grading shift. For \(j\in J_k\),
\begin{equation}
\label{eq:direct-multiplicity}
 m_{j,k}(\Lambda)
 =d_{j,k}(\Lambda)
 -\varepsilon_{i_j}^*\bigl(D_{j+1,k}(\Lambda)\bigr).
\end{equation}
In particular, if \(k\in J\), then
\(m_{k,k}(\Lambda)=\langle h_{i_k},\Lambda\rangle\).
If \(J_k\) is empty, then \(D_k(\Lambda)=\mathbf1\).
\end{theorem}

\begin{proof}
Fix \(k\) and \(\Lambda\), and abbreviate
\(D^{(p)}=D_{p,k}(\Lambda)\) for \(1\leq p\leq k+1\).
On each interval \([p,k]\) the selected positions form the leftmost
reduced subexpression of \(v_{[p,k]}\). An earlier choice in this
interval could replace the original block in the reduced subexpression
of \(v\), contradicting its leftmost property. Thus the operators at
positions \(p,\ldots,j-1\) agree with those for \(\mathbf w\), and the
self-dual seed module at \(j\in J\cap[p,k]\) is \(X_p^{(j)}\).
We now apply descending induction on \(p\), beginning with
\(D^{(k+1)}=\mathbf1\). We show that each omitted position \(j\)
introduces an exponent \(n_j\), and that for \(p\leq j\) the factor
\(X_p^{(j)}\) has the same exponent \(n_j\) in \(D^{(p)}\).
All identifications made during the induction are understood up to
grading shift.

Suppose that \(D^{(p+1)}\) has the asserted factorization, and write
\(i=i_p\), \(x=w_{[p+1,k]}\), and \(y=v_{[p+1,k]}\).
In all cases \(s_ix>x\). If \(p\notin J\), then \(s_i y>y\) and
\(v_{[p,k]}=s_i y\). The reflection identity in the proof of
\cite[Proposition~3.6(i)]{kashiwara2026seed} gives
\[
 D^{(p)}=M(s_i x\Lambda,s_i y\Lambda)
 \simeq\mathscr F_i(D^{(p+1)}).
\]
When \(x=y\), both determinantial modules are the unit and the identity
still holds. The functor \(\mathscr F_i\) is monoidal and carries each
\(X_{p+1}^{(j)}\) to \(X_p^{(j)}\), with its exponent unchanged.

If \(p\in J\), the leftmost rule on \([p,k]\) gives \(s_i y>y\) and
\(v_{[p,k]}=y\). Since the subexpression omits \(p\), we have
\(y<s_i x\). By \cite[Lemma~3.4]{kashiwara2026seed}, there is an
integer \(n_p\geq0\) such that
\begin{equation}
\label{eq:prefix-omitted-step}
 D^{(p)}\simeq L(i)^{\circ n_p}\circ\mathscr K_i(D^{(p+1)}).
\end{equation}
The interval seed modules are affreal and pairwise strongly commuting.
By \cite[Lemma~2.20(i)]{kashiwara2026seed}, \(\mathscr K_i\)
therefore acts on their simple product factor by factor. Each
\(X_{p+1}^{(j)}\) is replaced by \(X_p^{(j)}\) with its previous
exponent, and \(n_p\) copies of \(X_p^{(p)}=L(i)\) are added.
This also covers the empty product because
\(\mathscr K_i(\mathbf1)=\mathbf1\). This completes the induction.
At \(p=1\), we have \(X_1^{(j)}\simeq M_j\). After self-dual
normalization, the resulting factorization has
\(m_{j,k}(\Lambda)=n_j\).

We compute \(n_j\) at the step \(p=j\). By
Theorem~\ref{thm:parameter-minors}, the first PBW coordinate of
\(D^{(j)}\) for \((i_j,\ldots,i_k)\) is \(d_{j,k}(\Lambda)\).
The first coordinate of \(L(i_j)\) equals one. By
\eqref{eq:KF-prepend-K}, the first coordinate of
\(\mathscr K_{i_j}(D^{(j+1)})\) is
\(\varepsilon_{i_j}^*(D^{(j+1)})\). For \(j=k\) this last coordinate
is zero. Taking the first coordinate in
\eqref{eq:prefix-omitted-step} and using PBW additivity
(Lemma~\ref{lem:pbw-calculus}) now proves
\eqref{eq:direct-multiplicity}.

It remains to prove uniqueness of the exponents. By
Theorem~\ref{thm:KF-lusztig-parameters}, the restrictions
of the columns \(H_j\), \(j\in J_k\), to the rows in \(J_k\) form
an upper unitriangular matrix. If two seed monomials are isomorphic
up to shift, PBW additivity gives the same linear combination of
these columns for both, so their exponents agree.

Suppose \(D_k(\Lambda)\simeq A\circ B\) up to shift. Any word in the
character of either factor can be placed first in a shuffle occurring
in the character of \(D_k(\Lambda)\). Thus
\(\mathbf W(A)\cup\mathbf W(B)\subseteq\mathbf W(D_k(\Lambda))\),
so both factors lie in \(\mathscr C_w\). Work in the commutative domain
\(A_{\mathrm{cl}}=K_0(\mathscr C_w)/(q-1)K_0(\mathscr C_w)\). The classes
\(p_j=[M_j]_{q=1}\) are prime in \(A_{\mathrm{cl}}\)
\cite[p.~51, before Proposition~6.10]{kashiwara2026seed}.
The root-height grading is nonnegative and \((A_{\mathrm{cl}})_0=\mathbb Z\).
Since highest nonzero degrees add in a domain, the only units are
\(\pm1\). If a simple \(S\) is a convolution factor, then
\([S]_{q=1}\) divides \(\prod p_j^{m_{j,k}(\Lambda)}\) in \(A_{\mathrm{cl}}\).
By primality and cancellation, this divisor is a unit times a product
\(\prod p_j^{b_j}\) with \(0\leq b_j\leq m_{j,k}(\Lambda)\).
This product is the class of the simple seed monomial
\(\bigodot M_j^{\odot b_j}\). Self-dual simple classes form a
\(\mathbb Z\)-basis of \(A_{\mathrm{cl}}\), so the sign is positive and \(S\) is
this seed monomial up to grading shift. Consequently, every prime factor
is one of the \(M_j\). Conversely, each \(M_j\) is prime because its
class is prime and every positive-height simple has nonunit class.
\end{proof}

\subsection{Multiplicities from rigged configurations}
\label{subsec:rigged-multiplicities}

The model $\operatorname{RC}(\infty)$ represents each element of
$B(\infty)$ by a family of partitions, one for each color $a\in I$,
with an integer attached to each row \cite{ss2017rigged}. This integer
is the \emph{rigging}, or label, of the row. Write
$R=(\nu,\mathcal J)$ for such a configuration, where
$\nu=(\nu^{(a)})_{a\in I}$ records the partitions and $\mathcal J$
records the labels. The empty family of rows represents $\mathbf1$.
For a self-dual simple $S$, write $\operatorname{RC}(S)$ for the
configuration of its crystal element $b_S$.

Write $(\ell,z)\in R^{(a)}$ for a row of length $\ell$ and label $z$
in color $a$. Its \emph{colabel} is $P_\ell^{(a)}(\nu)-z$, where
the \emph{vacancy number} in $\operatorname{RC}(\infty)$ is
\[
 P_\ell^{(a)}(\nu)
   =-\sum_{b\in I} a_{ab}
       \sum_{L\in\nu^{(b)}}\min(\ell,L).
\]
The inner sum counts every row, including rows of equal length.
Equivalently, it counts the boxes in the first $\ell$ columns of
$\nu^{(b)}$. Set
\[
 \sigma_a(R)=\min\bigl(\{0\}\cup
   \{P_\ell^{(a)}(\nu)-z:(\ell,z)\in R^{(a)}\}\bigr).
\]
In particular, $\sigma_a(R)=0$ if color $a$ has no rows.
Salisbury and Scrimshaw show that $\varepsilon_a^*(R)=-\sigma_a(R)$
\cite[Proposition~4.6]{ss2018involution}.

\begin{corollary}\label{cor:rigged-multiplicity}
Fix $1\leq k\leq r$ and $\Lambda\in P^+$. Set
$R_p=\operatorname{RC}(D_{p,k}(\Lambda))$ for $1\leq p\leq k$ and
$R_{k+1}=\varnothing$. For $j\in J_k$, the multiplicity of $M_j$
in $D_k(\Lambda)$ is
\begin{equation}\label{eq:rigged-multiplicity}
 m_{j,k}(\Lambda)
   =\langle h_{i_j},v_{[j+1,k]}\Lambda\rangle
       +\sigma_{i_j}(R_{j+1}).
\end{equation}
\end{corollary}

\begin{proof}
The subexpression omits $j$, so $v_{[j,k]}=v_{[j+1,k]}$.
Substituting
$\varepsilon_{i_j}^*(D_{j+1,k}(\Lambda))=-\sigma_{i_j}(R_{j+1})$
in \eqref{eq:direct-multiplicity} gives \eqref{eq:rigged-multiplicity}.
\end{proof}

To use \eqref{eq:rigged-multiplicity}, form $R_{j+1}$ by applying
\eqref{eq:minor-crystal-recipe} to the interval $[j+1,k]$ in
$\operatorname{RC}(\infty)$. Thus the colabels are read before
position $j$ enters the interval. If $j=k\in J$, the interval is
empty and the formula gives $m_{k,k}(\Lambda)=\langle h_{i_k},\Lambda\rangle$.

\section{Interval coefficients and prime multiplicities}
\label{sec:multiplicities}

\subsection{Comparing adjacent prefixes}

For a nonzero module \(V\) of a fixed weight, write
\(\varepsilon_i^*(V)=\max\{n\geq0\mid E_i^{*n}V\ne0\}\).

\begin{lemma}\label{lem:terminal-string}
Let \(A\) and \(B\) be nonzero modules of fixed weights, and fix \(i\in I\). Then
\[
 \varepsilon_i^*(A\circ B)=\varepsilon_i^*(A)+\varepsilon_i^*(B).
\]
If \(B\) is simple and \(Z\) is a simple quotient of \(A\circ B\), then
\[
 \varepsilon_i^*(B)\leq\varepsilon_i^*(Z)
       \leq\varepsilon_i^*(A)+\varepsilon_i^*(B).
\]
\end{lemma}

\begin{proof}
By the character shuffle formula, every word of \(A\circ B\) is a
shuffle of a word of \(A\) and a word of \(B\). Its terminal string
of \(i\)'s uses only letters from the terminal \(i\)-strings of those
two words. The sum of the two maxima is attained by choosing, in each
factor, a word with a maximal terminal string and placing both terminal
strings last. This proves the equality. Since every word of a quotient
already occurs in the original module, the upper bound for \(Z\) follows.

For the lower bound, put \(n=\varepsilon_i^*(B)\). Up to grading shift,
\(B\) is the head of \(U\circ L(n\alpha_i)\), where
\(U=(\widetilde E_i^*)^n B\). Inducing this surjection with \(A\)
and composing with the quotient to \(Z\) gives
\((A\circ U)\circ L(n\alpha_i)\twoheadrightarrow Z\) up to shift.
Induction--restriction adjunction implies \(E_i^{*n}Z\ne0\).
\end{proof}

\begin{theorem}[Positive recursion and interval coefficients]
\label{thm:positive-KF-recursion}
For \(j,k\in J\) with \(j<k\), set \(t=i_k\), \(\lambda=\Lambda_t\),
\(x=w_{[j+1,k-1]}\), and \(y=v_{[j+1,k-1]}\). Define
\begin{equation}\label{eq:KF-interval-coefficients}
 c_{jk}=\varepsilon_{i_j}^*\bigl(M(xs_t\lambda,y\lambda)\bigr)
        -\varepsilon_{i_j}^*\bigl(M(x\lambda,y\lambda)\bigr).
\end{equation}
Then
\[
 0\leq c_{jk}\leq\varepsilon_{i_j}^*\bigl(M(xs_t\lambda,x\lambda)\bigr),
 \qquad
 c_{jk}=m_{j,k-1}(\lambda)-m_{j,k}(\lambda).
\]
For each \(k\in J\), these are the unique coefficients for which
\begin{equation}\label{eq:positive-KF-recursion}
 H_k=e_k+\sum_{\substack{j\in J\\j<k}}c_{jk}H_j .
\end{equation}
\end{theorem}

\begin{proof}
Fix \(k\in J\) and \(\lambda=\Lambda_{i_k}\). Because \(k\) is omitted,
appending \(i_k\) does not change the selected suffix at any position
\(q<k\). The new coordinate at \(k\) is
\(\langle h_{i_k},\lambda\rangle=1\). Hence
Theorem~\ref{thm:parameter-minors} and the zero extension in
Lemma~\ref{lem:pbw-calculus} give
\[
 \mathbf a^{\mathbf w}(D_k(\lambda))
 -\mathbf a^{\mathbf w}(D_{k-1}(\lambda))=e_k,
\]
where \(D_0(\lambda)=\mathbf1\).
By Theorem~\ref{thm:prefix-factorization-direct},
\(m_{k,k}(\lambda)=1\). Taking PBW parameters of the two seed
factorizations in that theorem gives
\[
 e_k=H_k+
   \sum_{\substack{j\in J\\j<k}}
       \bigl(m_{j,k}(\lambda)-m_{j,k-1}(\lambda)\bigr)H_j .
\]
By Theorem~\ref{thm:KF-lusztig-parameters}, the columns \(H_j\),
restricted to the rows in \(J\), form an upper unitriangular matrix.
This proves the uniqueness of the coefficients in
\eqref{eq:positive-KF-recursion}.

Fix \(j\in J\) with \(j<k\). The omitted last letter gives
\(d_{j,k}(\lambda)=d_{j,k-1}(\lambda)\). Subtracting the direct
multiplicity formula of Theorem~\ref{thm:prefix-factorization-direct}
at the two prefixes yields
\[
 m_{j,k-1}(\lambda)-m_{j,k}(\lambda)
 =\varepsilon_{i_j}^*(D_{j+1,k}(\lambda))
  -\varepsilon_{i_j}^*(D_{j+1,k-1}(\lambda)).
\]
The two interval modules on the right-hand side are
\(D_+=M(xs_t\lambda,y\lambda)\) and \(D_-=M(x\lambda,y\lambda)\),
respectively. We have therefore proved \eqref{eq:positive-KF-recursion}
with the coefficients in \eqref{eq:KF-interval-coefficients}.

The subword criterion and reducedness give \(y\leq x<xs_t\).
Thus the three extremal weights \(xs_t\lambda,x\lambda,y\lambda\)
are ordered as in \cite[Theorem~10.3.1]{kkko2018monoidal}. The cited
theorem gives an epimorphism
\[
 M(xs_t\lambda,x\lambda)\circ D_-\twoheadrightarrow D_+
\]
up to grading shift. Lemma~\ref{lem:terminal-string} applied with
\(i=i_j\) gives both bounds on
\(\varepsilon_{i_j}^*(D_+)-\varepsilon_{i_j}^*(D_-)\).
\end{proof}

\begin{remark}
For \(q,k\in J\) with \(q<k\), taking row \(q\) in
\eqref{eq:positive-KF-recursion} gives
\[
 c_{qk}=(H_k)_q-
      \sum_{\substack{j\in J\\q<j<k}}c_{jk}(H_j)_q.
\]
Thus, for a fixed \(k\), the coefficients can be computed in decreasing
order of \(q\). In finite type \(ADE\), choose a reduced word \(\mathbf h\)
for \(w_0v^{-1}\). In the right inductive Demazure weave of
\(\mathbf h\mathbf w\), let \(u_j\) be the trivalent vertex created at
position \(j\) of the \(\mathbf w\)-block. By
\cite[Proposition~4.4 and (4.2)]{bi2026parameters},
\(H_j=\eta_{u_j}^{\mathbf w}\). Comparing its recursion with
\eqref{eq:positive-KF-recursion} gives
\[
 c_{qk}=\gamma_{u_q}(e_{u_k,\mathrm{nw}}),
\]
where \(\gamma_{u_q}\) is the Lusztig cycle of \(u_q\) and
\(e_{u_k,\mathrm{nw}}\) is the northwest incoming edge of \(u_k\).
\end{remark}

\subsection{The coroot formula}

\begin{theorem}[Prime multiplicities in coroot coordinates]
\label{thm:prefix-determinantial-multiplicities}
Let \(1\leq k\leq r\) and \(\Lambda\in P^+\). For each \(j\in J_k\),
the multiplicity of \(M_j\) in \(D_k(\Lambda)\) is
\begin{equation}\label{eq:prefix-multiplicity-coroot}
 m_{j,k}(\Lambda)=
 \left\langle
  v_{[j,k]}^{-1}h_{i_j}
  -\sum_{\substack{q\in J_k\\j<q}}
      c_{jq}\,v_{[q,k]}^{-1}h_{i_q},\,\Lambda
 \right\rangle.
\end{equation}
\end{theorem}

\begin{proof}
By Theorem~\ref{thm:parameter-minors} on the prefix \([1,k]\),
Lemma~\ref{lem:pbw-calculus}, and the factorization in
Theorem~\ref{thm:prefix-factorization-direct},
\[
 \sum_{q\in J_k} d_{q,k}(\Lambda)e_q
 =\mathbf a^{\mathbf w}(D_k(\Lambda))
 =\sum_{j\in J_k}m_{j,k}(\Lambda)H_j .
\]
Substituting \(e_q=H_q-\sum_{j\in J,\,j<q}c_{jq}H_j\) on the left and
comparing coefficients of the linearly independent vectors \(H_j\)
gives
\begin{equation}\label{eq:prefix-multiplicity-pbw}
 m_{j,k}(\Lambda)=d_{j,k}(\Lambda)
 -\sum_{\substack{q\in J_k\\j<q}} c_{jq}\,d_{q,k}(\Lambda).
\end{equation}
Using
\(d_{q,k}(\Lambda)=\langle v_{[q,k]}^{-1}h_{i_q},\Lambda\rangle\)
now yields \eqref{eq:prefix-multiplicity-coroot}.
\end{proof}

\begin{corollary}\label{cor:adjacent-prefix-drop}
If \(j,k\in J\) and \(j<k\), then for every \(\Lambda\in P^+\),
\[
 m_{j,k-1}(\Lambda)-m_{j,k}(\Lambda)
      =c_{jk}\langle h_{i_k},\Lambda\rangle .
\]
\end{corollary}

\begin{proof}
Since \(k\) is omitted, \(d_{q,k}(\Lambda)=d_{q,k-1}(\Lambda)\)
for \(q\in J_{k-1}\) and
\(d_{k,k}(\Lambda)=\langle h_{i_k},\Lambda\rangle\).
Subtracting \eqref{eq:prefix-multiplicity-pbw} for the two prefixes
leaves only the term at \(q=k\).
\end{proof}

\subsection{Examples}

\begin{example}[An affine example in type \(A_2^{(1)}\)]
\label{ex:affine-A2-prefix-multiplicities}
Let \(I=\{0,1,2\}\), with \(a_{ii}=2\) and \(a_{ij}=-1\) for \(i\ne j\).
Take
\[
 \mathbf w=(0,1,2,0,1,2),\qquad v=s_1s_2.
\]
Put \(\delta=\alpha_0+\alpha_1+\alpha_2\). The roots of \(\mathbf w\) are
\[
 \beta_{2r+1}=r\delta+\alpha_0,\qquad
 \beta_{2r+2}=r\delta+\alpha_0+\alpha_1
 \qquad (r=0,1,2).
\]
All six roots are positive, so \(\mathbf w\) is reduced.
The leftmost reduced subexpression of \(v\) uses positions \(2,3\).
Thus \(J=\{1,4,5,6\}\) and \(M_1=L(\alpha_0)\), the simple module
of weight \(-\alpha_0\).

We compute \(c_{1k}\) from the interval formula
\eqref{eq:KF-interval-coefficients}.
For \(k=4,5,6\), set \(t=i_k\), \(\lambda=\Lambda_t\),
\(x=w_{[2,k-1]}\), and \(y=s_1s_2\).
The letters following \(s_1s_2\) in \(x\) fix \(\lambda\).
Hence \(x\lambda=y\lambda\) and the second minor in
\eqref{eq:KF-interval-coefficients} is the unit.
Put \(u_0=1_W\), \(u_1=s_1\), and \(u_2=s_1s_2\).
For each \(t\), we have \(u_t\lambda=y\lambda\), and \(s_0u_t\)
is a suffix of the reduced word for \(xs_t\). Thus \(s_0u_t\leq xs_t\).
The right string-length formula
\cite[Proposition~10.2.4(iv)]{kkko2018monoidal} gives
\[
 c_{1k}
 =\varepsilon_0^*\bigl(M(xs_t\lambda,y\lambda)\bigr)
 =\langle h_0,y\lambda\rangle
 =\langle h_0+h_1+2h_2,\Lambda_t\rangle.
\]
Here \(y^{-1}h_0=s_2s_1h_0=h_0+h_1+2h_2\).
For \(4\le j<k\le6\), the second endpoint of both minors is
\(\Lambda_{i_k}\), and \(\langle h_{i_j},\Lambda_{i_k}\rangle=0\).
Both right string lengths therefore vanish by
\cite[Proposition~10.2.4(iii)]{kkko2018monoidal}. It follows that
\[
 c_{14}=c_{15}=1,\qquad c_{16}=2,\qquad
 c_{45}=c_{46}=c_{56}=0.
\]
Writing \(H_k=\mathbf a^{\mathbf w}(M_k)\), the recursion
\eqref{eq:positive-KF-recursion} gives
\[
 H_1=e_1,\qquad H_4=e_4+e_1,\qquad
 H_5=e_5+e_1,\qquad H_6=e_6+2e_1 .
\]

Let \(a_i=\langle h_i,\Lambda\rangle\) for \(\Lambda\in P^+\).
The coroot \(v_{[1,k]}^{-1}h_0\) is \(h_0\) for \(k=1\),
\(h_0+h_1\) for \(k=2\), and \(h_0+h_1+2h_2\) for \(3\le k\le6\).
For \(4\le q\le k\), we have \(v_{[q,k]}=1_W\).
For example, $D_{2,3}(\Lambda)=\mathbf1$ because both positions are
selected. The direct formula \eqref{eq:direct-multiplicity} therefore
gives $m_{1,3}(\Lambda)=a_0+a_1+2a_2$. Substituting the coroots and
coefficients into \eqref{eq:prefix-multiplicity-coroot} gives
\[
\begin{aligned}
 D_1(\Lambda)&\simeq M_1^{\odot a_0},\\
 D_2(\Lambda)&\simeq M_1^{\odot(a_0+a_1)},\\
 D_3(\Lambda)&\simeq M_1^{\odot(a_0+a_1+2a_2)},\\
 D_4(\Lambda)&\simeq M_1^{\odot(a_1+2a_2)}\odot M_4^{\odot a_0},\\
 D_5(\Lambda)&\simeq M_1^{\odot 2a_2}\odot M_4^{\odot a_0}
                    \odot M_5^{\odot a_1},\\
 D_6(\Lambda)&\simeq M_4^{\odot a_0}\odot M_5^{\odot a_1}
                    \odot M_6^{\odot a_2}.
\end{aligned}
\]
For \(\Lambda=\Lambda_2\), the multiplicity two in
\(D_4(\Lambda_2)\) and \(D_5(\Lambda_2)\) can also be checked from
the endpoints. Both \(s_0\) and \(s_1\) fix \(\Lambda_2\), and
\[
 s_1s_2\Lambda_2-s_0s_1s_2\Lambda_2=2\alpha_0.
\]
Thus both modules are the unique self-dual simple over \(R(2\alpha_0)\),
namely \(M_1^{\odot 2}\). At the sixth position the calculation of
\(c_{16}\) above gives \(\varepsilon_0^*(D_{2,6}(\Lambda_2))=2\).
One can also read this value from the rigged configuration.
Applying \eqref{eq:minor-crystal-recipe} to $D_{2,6}(\Lambda_2)$
gives one row in each of the colors $0,1,2$, with respective
lengths and labels $(2,2)$, $(3,-3)$, and $(2,0)$.
The color-$0$ row has vacancy number $P_2^{(0)}=-2\cdot2+2+2=0$,
so its colabel is $0-2=-2$.
We also have \(D_{2,5}(\Lambda_2)=\mathbf1\) and
\(d_{1,5}(\Lambda_2)=d_{1,6}(\Lambda_2)=2\). The direct formula gives
\[
 m_{1,6}(\Lambda_2)=2-2=0,\qquad
 m_{1,5}(\Lambda_2)-m_{1,6}(\Lambda_2)=2=c_{16}.
\]
Both copies of \(M_1\) disappear when the sixth letter is added.
Since the earlier interval module is the unit, \(c_{16}\) also attains
the upper bound in Theorem~\ref{thm:positive-KF-recursion}.
\end{example}

\begin{example}[Cancellation in type \(A_3\)]
Take \(\mathbf w=(1,2,1,3,2,1)\), a reduced expression of \(w_0\),
and \(v=1_W\). Every position belongs to \(J\).
For \(j=1\) and \(k=6\), the interval in
\eqref{eq:KF-interval-coefficients} has
\[
 i_j=i_k=1,\qquad \lambda=\Lambda_1,\qquad
 x=s_2s_1s_3s_2,\qquad y=1_W .
\]
Since \(s_1\le x<xs_1\), \cite[Proposition~10.2.4(iv)]{kkko2018monoidal}
gives
\[
 \varepsilon_1^*\bigl(M(xs_1\lambda,\lambda)\bigr)
 =\varepsilon_1^*\bigl(M(x\lambda,\lambda)\bigr)
 =\langle h_1,\lambda\rangle=1.
\]
Hence \(c_{16}=0\). To compute \(H_6\), observe that \(c_{jk}=0\)
whenever \(i_j\ne i_k\), since the second endpoint is \(\Lambda_{i_k}\).
For \((j,k)=(1,3)\) and \((3,6)\), the open interval contains
no letter of color \(1\). In each case \(x\lambda=\lambda\) and
\(s_1\le xs_1\), so \(c_{13}=c_{36}=1\). Therefore
\[
 H_1=e_1,\qquad H_3=e_3+H_1,\qquad
 H_6=e_6+H_3=e_6+e_3+e_1.
\]
Thus $c_{16}=0$ while $(H_6)_1=1$: the contribution at position $1$
comes from $H_3$ in the recursion for $H_6$.
\end{example}

\section*{Acknowledgments}
The author thanks Masaki Kashiwara and Ryo Fujita for discussions
on this work. The author was supported by the China Scholarship
Council (No.~202506680034).

\section*{Use of AI tools}
The author used OpenAI's ChatGPT (GPT-6.2 Astra) to review the manuscript,
revise its exposition, and help reorganize and check the mathematical
arguments and examples.
OpenAI's Astra~6.2 drafted the introduction to rigged configurations,
the derivation of \eqref{eq:rigged-multiplicity} in
Section~\ref{subsec:rigged-multiplicities}, and the colabel calculation
in Example~\ref{ex:affine-A2-prefix-multiplicities}.

\end{document}